%% file: LiWang.tex
\documentclass[11pt,a4paper]{article}
\usepackage[numbers,sort&compress]{natbib}
\usepackage[colorlinks,
linkcolor=blue,
anchorcolor=green,
citecolor=magenta
]{hyperref}
\usepackage{mathrsfs,amssymb,amsfonts}

\usepackage{graphicx}
\usepackage{amsmath,amssymb,latexsym,color}
\usepackage[mathscr]{eucal}
\usepackage[numbers]{natbib}
\usepackage{bm}
\usepackage{subfigure}
\usepackage[top=1in, bottom=1in, left=1.25in, right=1.25in]{geometry}
\usepackage{enumitem}
\usepackage{enumitem}
\usepackage{indentfirst}
\usepackage{array}
\usepackage{graphicx}
\usepackage{setspace}
\usepackage{epstopdf}
\usepackage{enumitem}
\usepackage{amsthm}
\usepackage{tikz}
\usepackage{comment}

\newtheorem{theorem}{Theorem}[section]

\newtheorem{lemma}[theorem]{Lemma}
\newtheorem{claim}{Claim}
\newtheorem{remark}[theorem]{Remark}

\newtheorem{example}{Example}

\IfFileExists{CJK.sty}{\usepackage{CJK}}{}
\usepackage{geometry}
\begin{document}
	
	\setlength{\baselineskip}{14pt}
	\renewcommand{\abovewithdelims}[2]{
		\genfrac{[}{]}{0pt}{}{#1}{#2}}
	
	\title{\bf {On the K\H{o}nig--Egerv\'ary Theorem for Even-Order Paths in Graphs without Short Cycles}\footnote{This research is supported by the National Natural Science Foundation of China (12301453),  and the Project of Scientific Research Fund of Hunan Provincial Science and Technology Department (No. 2018WK4006).}}
	
	\author{ Pingshan Li\textsuperscript{a,b,c,d},\quad Tingting Wang\textsuperscript{a}\footnote{{\em E-mail address:} lips@xtu.edu.cn, wtt20260520@gmail.com (T. Wang)} \\
		{\textsuperscript{a}\footnotesize  School of Mathematics and Computational Science, Xiangtan University, Xiangtan, Hunan 411105, China}\\
		{\textsuperscript{b}\footnotesize Key Laboratory of Intelligent Computing$\And$Information Processing of Education, Xiangtan, Hunan, China}\\
		{\textsuperscript{c}\footnotesize Key Laboratory for Computation and Simulation in Science and Engineering, Xiangtan, Hunan, China}\\
		{\textsuperscript{d}\footnotesize National Center for Applied Mathematics in Hunan, Xiangtan, Hunan, China}\\
	}
	
	\date{}
	\maketitle
	\begin{abstract}
		\setlength{\parindent}{2em}
The K\H{o}nig--Egerv\'ary theorem is equivalent to the assertion that a graph is bipartite if and only if, in every induced subgraph, the matching number equals the vertex cover number. Bessy, Ochem, and Rautenbach [J. Graph
Theory, 91(1):73–87, 2019] generalized the matching number and the vertex cover number, thereby obtaining a $k$-path analogue of this theorem. For $k\geq2$, let $\mathcal{G}_k$ be the class of graphs in which, for every induced subgraph, the maximum number of pairwise vertex-disjoint paths of order $k$ equals the minimum cardinality of a vertex set that intersects every path of order $k$. They characterized $\mathcal{G}_3$ and $\mathcal{G}_4$, and observed that a complete description of $\mathcal{G}_k$ for general $k$ is all but impossible. For odd $k$ they therefore characterized $\mathcal{G}_k$ under the additional hypothesis that no cycle has length less than $k$, leaving the case of even $k\geq6$ open. In this paper we treat that case: we characterize $\mathcal{G}_k$ for every even $k=2s\geq4$ under the same hypothesis. In such a graph every nontrivial block is the $s$-subdivision of a connected bipartite multigraph, and the characterization describes the admissible attachments by two sets of conditions, one on the skeleton and one on the lengths of the paths that leave the block. Combined with the odd case, this yields a structural characterization under the same hypothesis for every $k\geq3$.
		
		
		\medskip
	\end{abstract}
	
	\section{Introduction}\label{section1}
	\setlength{\parindent}{2em}
	
The K\H{o}nig--Egerv\'ary theorem~\cite{Egervary1931,Konig1931} states
that the matching number of a bipartite graph equals its vertex cover
number; equivalently, a graph $G$ is bipartite if and only if
$\nu(F)=\tau(F)$ for every induced subgraph $F$ of $G$. Viewing an edge
as a path on two vertices leads naturally to analogous questions for
longer paths. For a positive integer $k$, a \emph{$k$-path} is a path on
$k$ vertices, not necessarily induced; a \emph{$k$-matching} is a family
of pairwise vertex-disjoint $k$-paths, and a \emph{$k$-vertex cover} is a
set of vertices intersecting every $k$-path. We denote by $\nu_k(G)$ the
maximum cardinality of a $k$-matching in $G$ and by $\tau_k(G)$ the
minimum cardinality of a $k$-vertex cover; clearly $\nu_k(G)\leq
\tau_k(G)$. Following Bessy, Ochem, and Rautenbach~\cite{Bessy2019}, let
$\mathcal{G}_k$ be the class of graphs $G$ such that
$\nu_k(F)=\tau_k(F)$ for every induced subgraph $F$ of $G$, and let
$\mathcal{G}'_k$ be the subclass of $\mathcal{G}_k$ consisting of the
graphs with no cycle of length less than $k$. Thus $\mathcal{G}_2$ is
precisely the class of bipartite graphs.

Among the studies devoted to these two parameters individually, most have
focused on the computational complexity of $\tau_k(G)$. For instance,
computing $\tau_k(G)$ is NP-hard for every fixed $k\geq2$, whereas both
$k$-matching and $k$-vertex cover admit linear-time algorithms on
trees~\cite{MasuyamaIbaraki1991,Bresar2011}. Further bounds and algorithms
appear in~\cite{Kardos2011,Bresar2013,MokeevMalyshev2020Algorithms}, and
Tu~\cite{Tu2022} surveys the $k$-vertex cover problem.

On the other hand, there is the so-called packing--covering line of
research---also referred to as path (or $C_3$) K\H{o}nig--Egerv\'ary
theorems---which aims to characterize the graphs $G$ satisfying
$\tau_k(G)=\nu_k(G)$. Alekseev and Mokeev~\cite{AlekseevMokeev2016}
characterized the graphs satisfying the hereditary packing--covering
equality for each of the families $\{P_3\}$ and $\{P_3,C_3\}$, with
copies taken as induced subgraphs; the second characterization describes
$\mathcal{G}_3$, since the vertices of a $3$-path induce either a $P_3$
or a $C_3$. Malyshev and Mokeev~\cite{MalyshevMokeev2019} gave
forbidden-subgraph and constructive characterizations of $\mathcal{G}_4$,
and Mokeev and Malyshev~\cite{MokeevMalyshev2020} obtained such
characterizations of $\mathcal{G}_5$. For odd $k$, Mokeev and
Malyshev~\cite{MokeevMalyshev2022} identified families of minimal
forbidden subgraphs for $\mathcal{G}_k$ and gave constructions of
subclasses; they also characterized membership in $\mathcal{G}_k$ for
graphs obtained from a cycle of length divisible by $k$ by attaching at
most one pendant path at each cycle vertex, the criterion being that some
residue class modulo $k$ along the cycle can be chosen so that every
pendant path rooted outside this class has length smaller than the
distance from its root to the class along the cycle.

Particularly, Bessy, Ochem, and Rautenbach~\cite{Bessy2019} gave structural
characterizations of $\mathcal{G}_3$ and $\mathcal{G}_4$. They also
pointed out that, because of the variety of graphs already exhibited by the results above, a complete description of $\mathcal{G}_k$ for general
$k$ is all but impossible; they were thus led to restrict attention to $\mathcal{G}'_k$, and characterized it for odd $k$. For even $k=2s$, they also proved the packing--covering equality for the $s$-subdivision of any connected bipartite multigraph containing a cycle~\cite[Lemma~4]{Bessy2019}. The characterization of $\mathcal{G}'_k$ remained open for even $k\geq6$.

In this paper we settle that case: for every even $k=2s\geq4$ we
characterize $\mathcal{G}'_k$. In such a graph every nontrivial block is
the $s$-subdivision of a connected bipartite multigraph, and the
characterization specifies the admissible attachments through two sets of
conditions, one on the skeleton and one on the lengths of the paths
leaving the block. Combined with the odd case, this yields a structural
characterization of $\mathcal{G}'_k$ for every $k\geq3$.

	\section{Preliminaries}\label{section2}

    All graphs are finite, simple, and undirected unless multigraphs
    are explicitly mentioned. Multigraphs may contain loops and
    parallel edges. A loop and a pair of parallel edges are regarded
    as cycles of lengths one and two, respectively.
    The length of a path is its number of edges, and a $k$-path is a
    path on $k$ vertices. A graph is $P_k$-free if it contains no
    $k$-path as a subgraph. We use the fact that $\nu_k$ and $\tau_k$
    are additive over components, with both parameters equal to zero
    on the empty graph.


  \begin{theorem}[Hall's Theorem \cite{Hall1935}]
    \label{lem:Hall}
    Let $H$ be a finite bipartite graph with bipartition
    $(U,W)$. Then $H$ contains a matching saturating $W$
    if and only if $|N_H(S)|\geq |S|$ for every
    $S\subseteq W$.
\end{theorem}

    \begin{lemma}[{\cite[Lemma~1]{Bessy2019}}]
        \label{lem:tree-reduction}
        Let $k$ be a positive integer. Suppose that $G=T\cup G'$,
        where $T$ is a tree and $V(T)\cap V(G')=\{x\}$.
        If $T$ contains a $k$-path and $T-x$ contains no $k$-path,
        then $\nu_k(G)=\nu_k(G'-x)+1$ and
        $\tau_k(G)=\tau_k(G'-x)+1$.
    \end{lemma}

    \begin{lemma}[{\cite[Theorem 2.2]{TuZhangShi2021}}]
        \label{lem:forest}
        Let $F$ be a forest and $k\geq2$.
        Then $\nu_k(F)=\tau_k(F)$.
    \end{lemma}


    For a positive integer $n$, write $[n]=\{1,\ldots,n\}$.

    \begin{lemma}[{\cite[Lemma~2(i) and (ii)]{Bessy2019}}]
        \label{lem:cycle-conditions}
        Let $k$ and $p$ be positive integers.
        \begin{enumerate}
            \item[\textup{(i)}]
            Every cycle of order at least $k$ in every graph in
            $\mathcal{G}_k$ has order $0$ modulo $k$.

            \item[\textup{(ii)}]
            A set $X$ of vertices of the cycle
            $C_{pk}:u_1u_2\ldots u_{pk}u_1$ of order $pk$ is a
            minimum $k$-vertex cover in $C_{pk}$ if and only if
            $X=\{u_{i+(j-1)k}:j\in[p]\}$ for some $i\in[k]$.
        \end{enumerate}
    \end{lemma}

    Now let $k=2s\geq 4$, and let $C$ be a cycle in a graph
    $G\in\mathcal{G}'_k$. By the definition of $\mathcal{G}'_k$,
    the cycle $C$ has order at least $2s$. Since
    $\mathcal{G}'_k\subseteq\mathcal{G}_k$,
    Lemma~\ref{lem:cycle-conditions}\textup{(i)} implies that
    $C$ has order $2sm$ for some positive integer $m$.
    Write $C=v_0v_1\cdots v_{2sm-1}v_0$. With this indexing,
    Lemma~\ref{lem:cycle-conditions}\textup{(ii)} says that the
    minimum $2s$-vertex covers of $C$ are precisely the sets
    $$X_r(C)=\{v_j:0\leq j<2sm,\ j\equiv r\pmod{2s}\}$$ with
    $r\in\mathbb{Z}_{2s}$. We call $r$ the \emph{phase} of $X_r(C)$.
    A path that starts on $C$ and otherwise lies outside $C$ can
    be extended along the cycle in either direction.

   For $\ell\in\{1,2,\ldots,s\}$, define
        $A_\ell(i):=\{i\}\cup\{i+d:d\in\mathbb{Z},\
        \ell+1\leq d\leq 2s-\ell-1\}$, where the elements of
        $A_\ell(i)$ are taken modulo $2s$. In particular,
            $A_{s-1}(i)=\{i,i+s\}$ and $A_s(i)=\{i\}$. The next lemma
    describes how these extensions restrict the phase of a minimum
    $2s$-vertex cover of $C$ and gives a sufficient condition for
    several such paths to admit a common phase.

    \begin{lemma}
        \label{lem:phase}
        Let $s\geq 2$ and $m\geq 1$ be integers, and set $k=2s$.
        Let $C=v_0v_1\cdots v_{2sm-1}v_0$ be a cycle in a graph
        $G\in\mathcal{G}'_k$.

        \begin{enumerate}
            \item[\textup{(1)}]
            Let $Q$ be a path in $G$ of length
            $\ell\in\{1,2,\ldots,s\}$ starting at $v_i$ and meeting
            $C$ only at $v_i$. If $X_r(C)$ is a $k$-vertex cover of
            $C\cup Q$, then $r\in A_\ell(i)$.

            \item[\textup{(2)}]
            Let $q\geq 1$ be an integer. For each $a\in[q]$, let
            $Q_a$ be a path in $G$ of length
            $\ell_a\in\{1,2,\ldots,s\}$ starting at $v_{i_a}$ and
            meeting $C$ only at $v_{i_a}$. These paths need not be
            pairwise vertex-disjoint. If $\sum_{a=1}^q\ell_a\leq 2s-1$,
            then $\bigcap_{a=1}^q A_{\ell_a}(i_a)\neq\varnothing$.
        \end{enumerate}
    \end{lemma}

    \begin{proof}
        To prove \textup{(1)}, suppose that $X_r(C)$ is a $k$-vertex
        cover of $C\cup Q$. If $v_i\in X_r(C)$, then
        $r\equiv i\pmod{2s}$, so $r\in A_\ell(i)$.
        Now suppose that $v_i\notin X_r(C)$. Take the clockwise
        direction on $C$ to be the direction of increasing subscripts,
        with vertex subscripts read modulo $2sm$. Let $v_{i+t}$ be
        the first vertex of $X_r(C)$ encountered clockwise from $v_i$.
        Since the vertices of $X_r(C)$ occur every $2s$ steps along
        $C$, we have $1\leq t\leq 2s-1$, and the first vertex of
        $X_r(C)$ encountered in the opposite direction is
        $v_{i+t-2s}$.
        Extend $Q$ from $v_i$ along $C$ in each direction, stopping
        just before the first vertex of $X_r(C)$ in that direction
        (see Figure~\ref{fig:phase-arc}). The two cycle segments
        contain $t$ and $2s-t$ vertices, respectively, counting
        $v_i$ in each. Since $Q$ meets $C$ only at $v_i$ and has
        $\ell$ vertices outside $C$, the resulting paths have
        $\ell+t$ and $\ell+2s-t$ vertices, respectively. Both paths
        avoid $X_r(C)$, so each has at most $2s-1$ vertices.
        Thus $\ell+t\leq 2s-1$ and $\ell+2s-t\leq 2s-1$, which
        give $\ell+1\leq t\leq 2s-\ell-1$. Since
        $v_{i+t}\in X_r(C)$, we have $r\equiv i+t\pmod{2s}$ and
        hence $r\in A_\ell(i)$.

        \begin{figure}[htbp]
            \centering
            \input{phase-arc.tex}
            \caption{Counting vertices on the two paths avoiding $X_r(C)$.}
            \label{fig:phase-arc}
        \end{figure}
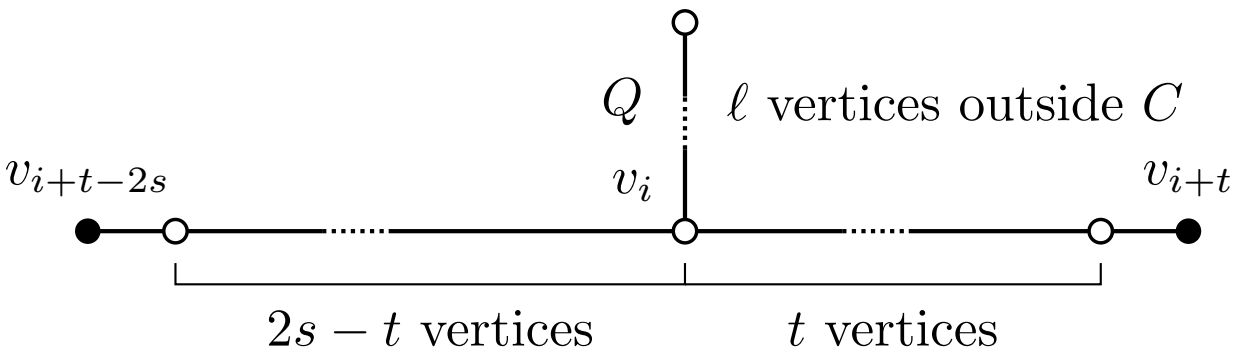

        To prove \textup{(2)}, suppose that
        $\sum_{a=1}^q\ell_a\leq 2s-1$, and let $F$ be the subgraph
        of $G$ induced by $V(C)\cup\bigcup_{a=1}^q V(Q_a)$.
        Each $Q_a$ has exactly $\ell_a$ vertices outside $C$, so
        $2sm\leq |V(F)|\leq 2sm+\sum_{a=1}^q\ell_a\leq 2sm+2s-1$.
        Since $C$ contains $m$ pairwise vertex-disjoint $2s$-paths,
        we have $m\leq\nu_{2s}(F)\leq
        \lfloor |V(F)|/(2s)\rfloor=m$.
        As $F$ is an induced subgraph of
        $G\in\mathcal{G}'_k\subseteq\mathcal{G}_k$, it follows that
        $\tau_{2s}(F)=\nu_{2s}(F)=m$.
        Let $X$ be a minimum $2s$-vertex cover of $F$. Then
        $X\cap V(C)$ is a $2s$-vertex cover of $C$. By
        Lemma~\ref{lem:cycle-conditions}\textup{(ii)},
        $\tau_{2s}(C)=m$, so $m\leq |X\cap V(C)|\leq |X|=m$.
        Thus $X\subseteq V(C)$ and $X$ is a minimum $2s$-vertex
        cover of $C$. By the same lemma, $X=X_r(C)$ for some
        $r\in\mathbb{Z}_{2s}$. Since $C\cup Q_a$ is a subgraph
        of $F$ for every $a\in[q]$, this set $X_r(C)$ is a
        $2s$-vertex cover of each $C\cup Q_a$. Part~\textup{(1)}
        therefore gives $r\in\bigcap_{a=1}^q A_{\ell_a}(i_a)$,
        as required.
    \end{proof}
	
	Finally, we consider cycles with short pendant
	paths.
	Attaching a pendant path of length $p$ at a
	vertex means identifying that vertex with one
	endpoint of a path with $p$ edges; when $p=0$,
	no vertex is added.
	We first recall the equality established in the
	proof of Lemma~7 of Bessy et al.
	
	\begin{lemma}[{\cite[proof of Lemma~7]{Bessy2019}}]
		\label{lem:odd-shortcircle}
		Let $k\geq3$ be an odd integer and let $m$
		be a positive integer.
		Suppose that $G\in\mathcal{G}'_k$ is obtained
		from a cycle $C_{mk}=u_1u_2\cdots u_{mk}u_1$
		by attaching, at each vertex $u_i$, a pendant
		path of length $p_i$, where
		$0\leq p_i<(k-1)/2$.
		Then $\nu_k(G)=\tau_k(G)=m$.
	\end{lemma}

	\begin{lemma}
        \label{lem:shortcircle}
        Let $k=2s\geq 4$ be an even integer, and let $m$ be a positive
        integer. Suppose that $G\in\mathcal{G}'_k$ is obtained from a
        cycle $C=u_1u_2\cdots u_{mk}u_1$ by attaching, at each vertex
        $u_i$, a pendant path of length $p_i$, where $0\leq p_i\leq s-1$.
        Then $\nu_k(G)=\tau_k(G)=m$.
    \end{lemma}

    \begin{proof}
        We adapt the packing argument in the proof of Lemma~7
        in~\cite{Bessy2019}. Suppose that $\nu_k(G)>m$. Among the induced
        subgraphs obtained by shortening pendant paths and retaining $C$,
        choose one with the fewest vertices subject to its $k$-matching
        number exceeding $m$, and denote it again by $G$. Since $C$
        contains $m$ disjoint $k$-paths, minimality implies that deleting
        the leaf of any pendant path of positive length reduces $\nu_k$
        to $m$. At least one such path exists, and deleting a vertex
        reduces $\nu_k$ by at most one. Hence $\nu_k(G)=m+1$.

        Fix a maximum $k$-matching $\mathcal P$. Each such leaf belongs
        to a path in $\mathcal P$, since otherwise its deletion would
        leave the packing intact. The path containing the leaf must reach
        $C$ and hence uses the full pendant path. Each packed path uses
        at most two pendant paths and thus at most $2(s-1)=k-2$ vertices
        outside $C$. In particular, each packed path meets $C$ in at
        least two vertices. Call a path in $\mathcal P$ \emph{special}
        if it uses a vertex outside $C$. The paths in $\mathcal P$
        together use $k(m+1)$ vertices, of which at most $mk$ lie on $C$.
        Thus at least $k$ lie outside $C$, so at least two paths are special.

        List the special paths in cyclic order as $P_1,\ldots,P_t$,
        following the direction of increasing vertex subscripts on $C$.
        Subscripts of special paths are taken modulo $t$, and subscripts
        of cycle vertices are taken modulo $mk$. Let $u_{a_j}\cdots u_{b_j}$ be the cycle portion of $P_j$,
        with subscripts increasing by one along this portion even when
        it passes from $u_{mk}$ to $u_1$.
        Let $\ell_j$ and $r_j$ be the lengths of its left and right
        legs at $u_{a_j}$ and $u_{b_j}$, respectively, with length zero
        for an absent leg. Its cycle portion has $k-\ell_j-r_j$ vertices,
        so $b_j=a_j+k-\ell_j-r_j-1$. Put $\lambda_j=a_j-\ell_j$ and
        $\rho_j=b_j+r_j$. Then $\lambda_j\equiv\rho_j+1\pmod{k}$.

        \noindent{\bf Claim.} If $\ell_j>0$, then after deleting the leaf of the left leg of $P_j$, every minimum $k$-vertex cover of the resulting graph has phase $\lambda_j\equiv a_j-\ell_j\pmod{k}$. If $r_j>0$, then after deleting the leaf of the right leg of $P_j$, every minimum $k$-vertex cover of the resulting graph has phase $\rho_j\equiv b_j+r_j\pmod{k}$.

         \noindent {\bf Proof of the Claim:} If $\ell_j>0$, deleting the leaf of the left leg of $P_j$ leaves an induced subgraph in $\mathcal{G}'_k$ with
        $k$-matching number $m$. Let $X$ be a minimum $k$-vertex cover
        of this subgraph. Then $|X|=m$, and all its vertices lie on $C$
        because $C$ contains $m$ disjoint $k$-paths. By
        Lemma~\ref{lem:cycle-conditions}(ii), $X$ is periodic on $C$. Thus every $k$ consecutive vertices on $C$ contain exactly one vertex of $X$.
        Each of the $m$ paths in $\mathcal P\setminus\{P_j\}$ contains a vertex of $X$. Thus $X$ avoids the cycle portion of $P_j$ and all unused cycle vertices, so its phase must be represented by an integer from $b_j+1$ to $a_j+k-1$. We split these integers into three groups, with the first group being empty when $r_j = 0$ and the third group being empty when $\ell_j = 1$, denoted as follows:
        $$b_j+1,\ldots,b_j+r_j~/ ~b_j+r_j+1=a_j+k-\ell_j~/~ a_j+k-\ell_j+1,\ldots,a_j+k-2,a_j+k-1.$$
        By Lemma~\ref{lem:phase}(1), the right leg at
        $u_{b_j}$ rules out the first group and the
        shortened left leg at $u_{a_j}$ rules out
        the last group.
        It follows that
        $\lambda_j\equiv b_j+r_j+1\equiv a_j-\ell_j\pmod{k}$
        is the only possible phase.
        Symmetrically, if $r_j>0$, then
        $\rho_j\equiv b_j+r_j\pmod{k}$
        is the only possible phase.     \qed

        For consecutive special paths $P_j,P_{j+1}$, let $g_j$ be the
        number of unused cycle vertices strictly between their cycle
        portions in the chosen direction. The remaining vertices in
        this gap belong to packed paths on $k$ consecutive cycle
        vertices, so \begin{equation}
            a_{j+1}\equiv b_j+g_j+1\pmod{k}.
        \end{equation}
        We may
        reposition these paths within the gap to put all $g_j$ unused
        vertices at either end. Call the right leg of $P_j$ and the
        left leg of $P_{j+1}$ the facing legs. If $g_j>0$ and either
        facing leg is absent, place an unused vertex next to the
        corresponding special path at that end. Extend its cycle portion
        by this vertex and shorten its other leg by one edge. The
        resulting packing has size $m+1$ and avoids the original leaf
        of that leg, contrary to minimality. Hence $g_j=0$ whenever
        $r_j=0$ or $\ell_{j+1}=0$.

        We distinguish two cases according to whether there is an index $j$ for which both $r_j>0$ and $\ell_{j+1}>0$.
        \begin{itemize}
            \item Suppose that $r_j>0$ and $\ell_{j+1}>0$ for some $j$.

        \hspace{2.0em} By reversing and relabelling the cycle if necessary, we may
        assume that $r_j\leq\ell_{j+1}$. Place the $g_j$ unused
        vertices immediately after $u_{b_j}$. After deletion of the
        leaf of the right leg of $P_j$, the cover of phase $\rho_j$
        meets the other $m$ packed paths and therefore avoids these
        unused vertices. If $g_j\geq r_j$, then $u_{b_j+r_j}$ would be one of these unused vertices, although it belongs to the cover of phase $\rho_j$. Hence $g_j\leq r_j-1$.
        Put $q=r_j-g_j-1$. By (1), $\rho_j\equiv a_{j+1}+q\pmod{k}$, where
        $0\leq q\leq \ell_{j+1}-1$. By Lemma~\ref{lem:phase}(1), the left leg of $P_{j+1}$ excludes every such phase with $q>0$. Thus $\rho_j\equiv a_{j+1}\pmod{k}$.
        If $\ell_j>0$, deleting the leaf of the left leg of $P_j$ instead would force phase $\lambda_j\equiv\rho_j+1\equiv a_{j+1}+1\pmod{k}$. The left leg of $P_{j+1}$ would still be present and would exclude this phase. Thus $\ell_j=0$.

       \hspace{2.0em} Consider the preceding special path $P_{j-1}$.
        Since  $\ell_j=0$, we have $g_{j-1}=0$ and hence
        $b_{j-1}\equiv a_j-1\equiv\rho_j\equiv a_{j+1}\pmod{k}$. So we can obtain that $P_{j-1}\not=P_{j+1}$ (In fact, suppose that $P_{j-1}=P_{j+1}$, then $u_{b_{j-1}}=u_{b_{j+1}}$, so
        $b_{j+1}\equiv a_{j+1}\pmod{k}$. This is impossible because
        the cycle portion of $P_{j+1}$ has between two and $k-1$
        vertices.)

         \hspace{2.0em}If $r_{j-1}=0$, then $P_{j-1}$ has a left leg. By the claim,  we have $\lambda_{j-1}\equiv b_{j-1}+1
        \equiv a_{j+1}+1\pmod{k}$. However,  the left leg of $P_{j+1}$ implies that the phase $\lambda_{j-1}\not=a_{j+1}+1$ by Lemma~\ref{lem:phase}(1). Hence $r_{j-1}>0$. The claim forces phase
        $\rho_{j-1}\equiv a_{j+1}+r_{j-1}\pmod{k}$. By
        Lemma~\ref{lem:phase}(1), the left leg of $P_{j+1}$ permits
        this phase only if $r_{j-1}>\ell_{j+1}$. On the other hand,
        recall that $\ell_{j+1}>0$, the claim forces phase
        $\lambda_{j+1}\equiv b_{j-1}-\ell_{j+1}\pmod{k}$. By the
        same lemma, the right leg of $P_{j-1}$ permits this phase
        only if $\ell_{j+1}>r_{j-1}$, a contradiction.

        \item Suppose that for every $j$, at least one of $r_j$ and
        $\ell_{j+1}$ is zero.

        \hspace{2.0em} If some special path has a right leg,
        its successor has no left leg and, being special, must have a right leg. Iterating this argument around the cycle, we conclude that in
        this case every special path has only a right leg. Thus, after
        reversing the orientation if necessary, we may assume that all
        special paths have only left legs. It follows that $g_j=0$ for
        every $j$. There are at least three special paths, since each
    	uses at most $s-1$ vertices outside the cycle. Choose three consecutive
    	special paths $P_j,P_{j+1},P_{j+2}$ with $\ell_{j+1}\leq\ell_{j+2}$,
    	which is possible in cyclic order.
       Note that $\ell_j>0$. Then $r_j=0$. By equation (1), we have  $b_j+1\equiv a_{j+1}\pmod{k}$  and $b_{j+1}+1\equiv a_{j+2}\pmod{k}$ as $g_j=g_{j+1}=0$.
      By the claim, we have $b_{j+1}\equiv a_{j+1}-\ell_{j+1}-r_{j+1}-1\equiv a_{j+1}-\ell_{j+1}-1 \pmod{k},$ and we obtain the phase is $\lambda_j\equiv b_j+r_j+1\equiv b_j+1\equiv a_{j+1}
        \equiv a_{j+2}+\ell_{j+1}\pmod{k}$. However, the left leg
        of $P_{j+2}$ excludes this phase by Lemma~\ref{lem:phase}(1).
        This is again a contradiction.
        \end{itemize}
From the analysis above, we obtain that $\nu_k(G)=m$ in the original graph. Since $G\in\mathcal{G}'_k$, it follows that $\tau_k(G)=m$ as well.
    \end{proof}

	\section{GRAPHS IN $\mathcal{G}'_k$}\label{section3}
	
	Fix an even integer $k=2s\geq4$.
	We characterize the graphs in $\mathcal{G}'_k$ by
	describing their nontrivial blocks and the attachments
	allowed at the vertices of those blocks.
	
	A vertex $x$ of a graph $G$ is a cutvertex if $G-x$
	has more connected components than $G$.
	A block of $G$ is a maximal connected subgraph of $G$
	having no cutvertex.
	A block is trivial if it is isomorphic to $K_1$ or
	$K_2$, and nontrivial otherwise.
	By maximality, every block is an induced subgraph of $G$.
	
	For a positive integer $r$, the $r$-subdivision
	$\operatorname{Sub}_r(H)$ of a multigraph $H$ is
	obtained by replacing every non-loop edge $uv$ with
	a $u$--$v$ path of length $r$ and every loop at a
	vertex $u$ with a cycle of length $r$ containing $u$.
	All newly introduced vertices are distinct and lie
	outside $V(H)$.
	We identify the vertices of $H$ with their corresponding
	vertices in the subdivision and call them old vertices.
	All other vertices are internal subdivision vertices,
	and $H$ is the skeleton of the representation.
	
	If $B$ is a nontrivial block of $G$, then every
	component of
	$G-V(B)$ is adjacent to at most one vertex of $B$.
	Indeed, if a component were adjacent to two distinct vertices of
	$B$, there would be a path $P$ whose endpoints are those two
	vertices and whose internal vertices lie outside $V(B)$. Then $B\cup P$ would be a larger connected
	subgraph without a cutvertex, contrary to the maximality of $B$.
	For $x\in V(B)$, let $h_B(x)$ be the maximum length of a path in
	$G$ that starts at $x$ and meets $B$ only at $x$. We allow the
	path consisting only of $x$. By the preceding observation and the
	connectedness of $B-x$, we have $h_B(x)>0$ if and only if $x$ is a
	cutvertex of $G$.
	
	The attachment conditions below depend on these heights
	and on the chosen subdivision representation of the block.
	Let $\mathcal{H}'_k$ be the class of all graphs $G$
	with no cycle of length less than $k$ such that every
	nontrivial block $B$ admits a representation
	$B=\operatorname{Sub}_s(H)$, where $H$ is a connected
	loopless bipartite multigraph containing a cycle, and
	the representation satisfies at least one of
	\textup{(I)} and \textup{(II)} below.
	For an edge $e=uv\in E(H)$, we write its subdivision path as
	$ux_1^e\cdots x_{s-1}^ev$ when the internal vertices are indexed
	from $u$ to $v$.
	For $u\in V(H)$, let $N_H(u)$ denote the set of
	distinct neighbours of $u$ in $H$.
	
	\begin{enumerate}
		\item[(I)]
		$h_B(x_j^e)\leq\min\{j-1,s-j-1\}$
		for every $e\in E(H)$ and
		$j\in\{1,\ldots,s-1\}$.
		
		\item[(II)]
		There is a bipartition $(U,W)$ of $H$ such that,
		with the subdivision path of each edge $e=uw$
		indexed from $u\in U$ to $w\in W$, the following
		conditions hold.
		
		\begin{enumerate}
			\item[(II1)]
			$h_B(u)\leq s-1$ for every $u\in U$.
			
			\item[(II2)]
			$h_B(x_j^e)\leq s-j-1$ for every
			$e\in E(H)$ and $j\in\{1,\ldots,s-1\}$.
			
			\item[(II3)]
			If $|V(H)|\geq3$, then $|N_H(u)|=2$
			for every $u\in U$.
			
			\item[(II4)]
			If $|V(H)|\geq3$, then every edge
			$e=uw\in E(H)$ for which $h_B(x_j^e)\geq j$
			for some $j\in\{1,\ldots,s-1\}$ is the unique
			edge of $H$ joining $u$ and $w$.
		\end{enumerate}
	\end{enumerate}
	
	A nontrivial block $B$ is of Type~I in $G$ if it admits a
	representation as above satisfying \textup{(I)}, and of Type~II
	in $G$ if it admits one satisfying \textup{(II)}.
	
	\begin{lemma}
		\label{lem:heredity}
		Let $s\geq2$. Then the class
		$\mathcal{H}'_{2s}$ is hereditary.
	\end{lemma}
	
	\begin{proof}
		Let $G\in\mathcal{H}'_{2s}$ and let $G'$ be an
		induced subgraph of $G$. Since every cycle of
		$G'$ is a cycle of $G$, the graph $G'$ contains
		no cycle of length less than $2s$.
		Let $B'$ be a nontrivial block of $G'$. Then
		$B'$ is contained in a nontrivial block $B$ of
		$G$. Choose a representation
		$B=\operatorname{Sub}_s(H)$ satisfying (I) or
		(II). Every vertex of $B'$ has degree at least
		two in $B'$. Thus, if an internal subdivision
		vertex belongs to $B'$, both of its incident
		edges in $B$ belong to $B'$. Applying this
		observation along the corresponding subdivision
		path shows that the entire path belongs to $B'$.
		Hence $B'=\operatorname{Sub}_s(K)$ for a connected
		bipartite submultigraph $K$ of $H$ containing
		a cycle. Moreover, $K$ has no cutvertex, since
		any cutvertex of $K$ would also be a cutvertex
		of $B'$.
		
		We write $h_B$ and $h_{B'}$ for the heights in
		$G$ and $G'$, respectively. Any path of positive
		length in $G'$ starting at an internal subdivision
		vertex of $B'$ and otherwise outside $B'$ must
		leave $B$ on its first edge, since both neighbours
		of that vertex in $B$ belong to $B'$. By the block
		attachment property, the path cannot return to
		$B$. Therefore,
		\begin{equation}
			\label{eq:height-comparison}
			h_{B'}(x_j^e)\leq h_B(x_j^e)
		\end{equation}
		for every $e\in E(K)$ and $j\in\{1,\ldots,s-1\}$.
		If the chosen representation of $B$ satisfies (I),
		then \eqref{eq:height-comparison} implies that
		$h_{B'}(x_j^e)\leq\min\{j-1,s-j-1\}$.
		Thus $B'$ is of Type~I.
		
		We may therefore assume that the chosen
		representation of $B$ satisfies (II), with
		bipartition $(U,W)$. Give $K$ the bipartition
		inherited from $(U,W)$.
		We distinguish two cases.
		
		\medskip
		\noindent
		\textbf{Case 1. $|V(K)|=2<|V(H)|$.}
		
		Since $K$ contains a cycle and has only two
		vertices, every edge of $K$ has a parallel edge
		in $K$, and hence in $H$.
		By (II4) for $B$, we have $h_B(x_j^e)\leq j-1$
		for every $e\in E(K)$ and
		$j\in\{1,\ldots,s-1\}$.
		Combining this with (II2) for $B$ and
		\eqref{eq:height-comparison}, we obtain
		$h_{B'}(x_j^e)\leq h_B(x_j^e)
		\leq\min\{j-1,s-j-1\}$.
		Thus $B'$ satisfies (I) and is of Type~I.
		
		\medskip
		\noindent
		\textbf{Case 2. $|V(K)|\geq3$ or $|V(K)|=|V(H)|=2$.}
		
		We first show that $N_K(u)=N_H(u)$ for every
		$u\in U\cap V(K)$.
		If $|V(K)|\geq3$, then $|N_K(u)|\geq2$ since
		$K$ is connected and has no cutvertex, whereas
		$|N_H(u)|=2$ by (II3).
		Since $N_K(u)\subseteq N_H(u)$, it follows that
		$N_K(u)=N_H(u)$ and hence $|N_K(u)|=|N_H(u)|=2$,
		as required by (II3) for $B'$.
		If $|V(K)|=|V(H)|=2$, then $|N_K(u)|=|N_H(u)|=1$, and hence
		$N_K(u)=N_H(u)$. We now verify (II1), (II2), and (II4).
		
		\medskip
		\noindent
		\emph{Verification of (II1).}
		Let $u\in U\cap V(K)$, and let $P$ be a path
		of positive length in $G'$ starting at $u$
		and otherwise outside $B'$.
		If the second vertex of $P$ lies outside $V(B)$,
		then, by the block attachment property, all
		vertices of $P$ other than $u$ lie outside $V(B)$.
		Hence (II1) for $B$ gives
		$|E(P)|\leq h_B(u)\leq s-1$.
		Otherwise, $P$ starts along the subdivision
		path of an edge $e=uw\in E(H)\setminus E(K)$.
		Since $w\in N_H(u)=N_K(u)$, we have
		$w\in V(B')$, and hence $P$ cannot reach $w$.
		The internal vertices of the subdivision path
		have degree two in $B$, and $P$ cannot return
		to $B$ once it leaves $B$.
		Thus the portion of $P$ in $B$ is an initial
		segment $ux_1^e\cdots x_j^e$ for some
		$j\in\{1,\ldots,s-1\}$.
		By (II2) for $B$, we obtain
		$|E(P)|\leq j+h_B(x_j^e)\leq s-1$.
		In either case, $|E(P)|\leq s-1$.
		Consequently, $h_{B'}(u)\leq s-1$ for every
		$u\in U\cap V(K)$, which proves (II1).
		
		\medskip
		\noindent
		\emph{Verification of (II2).}
		By \eqref{eq:height-comparison} and (II2) for $B$,
		we have $h_{B'}(x_j^e)\leq h_B(x_j^e)
		\leq s-j-1$ for every $e\in E(K)$ and
		$j\in\{1,\ldots,s-1\}$.
		Thus (II2) holds.
		
		\medskip
		\noindent
		\emph{Verification of (II4).}
		Suppose that $|V(K)|\geq3$ and that
		$h_{B'}(x_j^e)\geq j$ for some $e\in E(K)$
		and $j\in\{1,\ldots,s-1\}$.
		By \eqref{eq:height-comparison},
		we have $h_B(x_j^e)\geq j$.
		It follows from (II4) for $B$ that $e$ is the
		unique edge joining its endvertices in $H$.
		Since $K$ is a submultigraph of $H$, the same
		holds in $K$. Thus (II4) holds.
		Consequently, $B'$ satisfies (II) and is of Type~II.
		
		Since $B'$ was chosen arbitrarily, every
		nontrivial block of $G'$ admits a representation
		satisfying (I) or (II).
		Together with the fact that $G'$ contains no
		cycle of length less than $2s$, this implies
		that $G'\in\mathcal{H}'_{2s}$.
	\end{proof}
	
	\begin{lemma}
		\label{lem:lift}
		Let $s\geq2$ be an integer, and let $J$ be a
		connected loopless multigraph containing a cycle. If $M$ is a matching
		of $J$ with $|M|=m$, then $\operatorname{Sub}_s(J)$ contains
		$m$ pairwise vertex-disjoint $2s$-paths.
		Moreover, if $x^*$ is a vertex not saturated by $M$,
		then there exists an edge $e_0\in E(J)\setminus M$
		incident with $x^*$ such that these paths can be chosen
		to avoid $x^*$ and all internal subdivision vertices
		of $e_0$.
	\end{lemma}
	
	\begin{proof}
Contract the non-loop edges of $M$ one by one to obtain a connected multigraph $L$, retaining all resulting loops and parallel edges. Each such contraction decreases both the number of vertices and the number of edges by one and preserves connectivity, so $L$ has exactly as many independent cycles as $J$. Hence $L$ contains a cycle, where loops and pairs of parallel edges are regarded as cycles of length one and two, respectively. Choose a spanning tree of $L$ and add one edge outside the tree to obtain a connected spanning subgraph $L_0$ with exactly one cycle. Orient this cycle cyclically and all other edges of $L_0$ towards the cycle. Thus every vertex of $L$ has exactly one designated outgoing edge in $L_0$, and the designated outgoing edges are pairwise distinct.
		
		For each $e\in M$, let $z_e$ be the vertex obtained
		by contracting $e$, and let $f(e)$ be the edge of
		$J$ corresponding to the designated outgoing edge of $z_e$.
		Then $f:M\to E(J)\setminus M$ is injective, and
		$f(e)$ shares at least one endpoint with $e$.
		Choose a common endpoint $a_e$.
		Take the entire subdivided path corresponding to
		$e$ and the initial segment of length $s-1$ of
		the subdivided path corresponding to $f(e)$,
		starting at $a_e$.
		These two paths meet only at $a_e$, so their union
		is a path of length $2s-1$, that is, a $P_{2s}$.
		Since $s-1<s$, the only old vertices used by
		this path are the two endpoints of $e$.
		Since $M$ is a matching, $f$ is injective, and
		$f(M)\cap M=\varnothing$, the resulting paths
		are pairwise vertex-disjoint.
		
		Finally, suppose that $x^*$ is not saturated by $M$,
		and identify it with its unchanged image in $L$.
		Let $e_0$ be the edge of $J$ corresponding to its
		designated outgoing edge in $L_0$.
		Then $e_0$ is incident with $x^*$ and does not
		belong to $M$.
		Moreover, the distinctness of the designated
		outgoing edges gives $e_0\notin f(M)$.
		Thus none of the constructed paths uses an internal
		subdivision vertex of $e_0$.
		They also avoid $x^*$, since their old vertices
		are endpoints of edges of $M$.
		This proves the strengthened conclusion.
	\end{proof}

	\begin{lemma}
        \label{lem:typeII}
        Let $k=2s\geq4$, and let $G\in\mathcal{H}'_k$.
        Let $B$ be a nontrivial block of $G$ of Type~II,
        with a representation $B=\operatorname{Sub}_s(H)$
        and a bipartition $(U,W)$ of $H$ satisfying
        (II1)--(II4).
        Put $R=G-V(B)$.
        Then $\nu_k(G)=|W|+\nu_k(R)$ and
        $\tau_k(G)=|W|+\tau_k(R)$.
    \end{lemma}
	
	\begin{proof}
		We first show that every $P_{2s}$ in $G$ that intersects $B$ contains a vertex of $W$.
		Since $B$ is a block, every component of $G-V(B)$ has at most one neighbour in $B$. It follows that a simple path cannot leave $B$ and subsequently re-enter it. Thus its intersection with $B$, whenever nonempty, is a subpath.
		Suppose, for a contradiction, that a $P_{2s}$,
		say $P$, intersects $B$ and avoids $W$.
		Let $Q=P\cap B$, and let $z,z'$ be its endvertices,
		allowing $z=z'$ when $Q$ consists of a single vertex.
		Since $B-W$ consists of disjoint subdivided stars
		centred at the vertices of $U$, let $d(z)$ denote
		the distance from $z$ to the centre of its star.
		By (II1) and (II2), we have
		$h_B(z)\leq s-d(z)-1$.
		Moreover, since $Q$ lies in one of these stars,
		$|V(Q)|\leq d(z)+d(z')+1$.
		The two end segments of $P$ extending from $z$ and $z'$
		contain at most $h_B(z)$ and $h_B(z')$ vertices outside
		$B$, respectively.
		Consequently,
		$|V(P)|\leq h_B(z)+|V(Q)|+h_B(z')
		\leq 2s-1$, a contradiction.
		
		We next show that $H$ has a matching saturating $W$.
		If $|V(H)|=2$, this follows immediately from the
		existence of a cycle in $H$.
		Suppose that $|V(H)|\geq3$.
		Since $B$ is a block, $H$ has no cutvertex, and
		hence every vertex of $H$ has at least two distinct
		neighbours. Let $\underline{H}$ be the underlying
		simple graph of $H$. For every $S\subseteq W$,
		counting edges between $S$ and $N_H(S)$ in
		$\underline{H}$ and using (II3), we obtain
		$2|S|\leq e_{\underline{H}}(S,N_H(S))\leq2|N_H(S)|$.
		By Theorem \ref{lem:Hall},  there exists a matching $M$ of $H$
		saturating $W$.
		By Lemma~\ref{lem:lift}, $B=\operatorname{Sub}_s(H)$
		contains $|W|$ pairwise vertex-disjoint $2s$-paths.
		
		Let $\mathcal{M}$ be a maximum $k$-matching of $G$.
        By the preceding observation, every path in
        $\mathcal{M}$ intersecting $B$ contains a vertex
        of $W$. Since the paths in $\mathcal{M}$ are
        pairwise vertex-disjoint, at most $|W|$ of them
        intersect $B$. All the remaining paths lie in
        $R=G-V(B)$. Hence $\nu_k(G)\leq |W|+\nu_k(R)$.
		Conversely, the $|W|$ pairwise vertex-disjoint
		$2s$-paths in $B$, together with a maximum
		$k$-matching of $R$, form a $k$-matching of $G$.
		Thus $\nu_k(G)\geq |W|+\nu_k(R)$. Consequently, $\nu_k(G)=|W|+\nu_k(R)$.
		Finally, let $X_R$ be a minimum $k$-vertex cover
        of $R$. Since every $P_{2s}$ intersecting $B$
        contains a vertex of $W$, the set $W\cup X_R$
        is a $k$-vertex cover of $G$. Hence
        $\tau_k(G)\leq |W|+\tau_k(R)$.
        Conversely, let $X$ be any $k$-vertex cover of $G$.
        Since $B$ contains $|W|$ pairwise vertex-disjoint
        $2s$-paths, we have $|X\cap V(B)|\geq |W|$.
        Moreover, $X\cap V(R)$ is a $k$-vertex cover
        of $R$, so $|X\cap V(R)|\geq\tau_k(R)$.
        Therefore, $\tau_k(G)\geq |W|+\tau_k(R)$.
        Combining the two inequalities, we obtain
        $\tau_k(G)=|W|+\tau_k(R)$.
        This completes the proof.
	\end{proof}

	The \emph{block-cutvertex tree} is the bipartite tree whose vertices are the blocks and the cutvertices of $G$, a block being adjacent to a cutvertex whenever the latter lies in the former.

	\begin{lemma}
        \label{lem:typeI}
        Let $k=2s\geq4$, and let $G$ be a connected graph
        in $\mathcal{H}'_k$ whose nontrivial blocks are all
        of Type~I. Then $\nu_k(G)=\tau_k(G)$.
    \end{lemma}
	
	\begin{proof}
		
		We proceed by induction on $|V(G)|$.
        By the proof of Lemma~\ref{lem:heredity},
        every nontrivial block of every induced subgraph
        of $G$ is of Type~I.
        Thus the induction hypothesis applies to every
        component of a proper induced subgraph of $G$.
        Since $\nu_k$ and $\tau_k$ are additive over
        components and both vanish on the empty graph,
        the equality also holds for every proper induced
        subgraph of $G$.
		The assertion is immediate if $G$ contains no $P_k$.
		If $G$ is a tree, it follows from
		Lemma~\ref{lem:forest}.
		If $G$ is a cycle, its $s$-subdivision representation
		with a bipartite skeleton gives $k\mid |V(G)|$,
		and hence $\nu_k(G)=\tau_k(G)=|V(G)|/k$.
		Thus we may assume that $G$ is neither a tree
		nor a cycle.
		
		Let $B=\operatorname{Sub}_s(H)$ be a nontrivial block
		of $G$ with a Type I representation, and let $X$
		be the set of cutvertices of $G$ belonging to $B$.
		For each $x\in V(B)$, let $G_x$ be the component of
		$G-(V(B)\setminus\{x\})$ containing $x$.
		In particular, $G_x$ consists only of $x$ if
		$x\notin X$.
		By the block attachment property, $G_x-x$ has no
		neighbours outside $G_x$.
		
		If $X=\varnothing$, then $G=B$.
		Let $M$ be a maximum matching and $C$ a minimum
		vertex cover of $H$. Since $H$ is bipartite, the K\H{o}nig--Egerv\'ary theorem gives $|M|=|C|$.
		Lemma~\ref{lem:lift} gives $|M|$ pairwise
		vertex-disjoint $k$-paths in $B$.
		Moreover, every $P_k$ in $B$ contains the full
		subdivision of an edge of $H$, since a path
		containing at most one old vertex has at most
		$2s-1$ vertices.
		Hence $C$ is a $k$-vertex cover of $G$, and
		$\nu_k(G)\geq |M|=|C|\geq\tau_k(G)$.
		Together with $\nu_k(G)\leq\tau_k(G)$, this proves
		the assertion in this case.
		
		We may therefore assume that $X\neq\varnothing$.
		We  now choose $B$ so that at most one of the graphs $G_x$, $x\in X$, is not a tree. If there is only one nontrivial block, all the graphs $G_x$ are trees. Otherwise, choose $B$ to correspond to a leaf of the minimal subtree of the block--cutvertex tree spanning all nontrivial block nodes. Only one branch of the minimal subtree incident with the node corresponding to $B$ can contain other nontrivial block nodes. Since every cycle lies in a nontrivial block, at most one $G_x$ contains a cycle.
		If such an exceptional graph $G_{x^*}$ exists,
		then it contains a cycle. A shortest path from
		$x^*$ to a cycle in $G_{x^*}$, followed by
		$k-1$ consecutive edges of that cycle, gives
		a path of length at least $k-1$ starting at
		$x^*$ and otherwise outside $B$.
		Hence $h_B(x^*)\geq k-1\geq s$.
		Since every internal subdivision vertex satisfies
		the Type I bound, $x^*$ must be an old vertex.
		If every $G_x$, $x\in X$, is a tree, choose any
		old vertex as $x^*$.
		Thus, in either case, $x^*\in V(H)$ and $G_x$
		is a tree for every $x\in V(B)\setminus\{x^*\}$.
		Suppose that some $G_x$ with $x\neq x^*$ contains a $P_k$.
		Root $G_x$ at $x$, and choose a vertex $y$ of
		maximum depth whose descendant subtree $T_y$
		contains a $P_k$.
		Then $T_y-y$ is $P_k$-free, and $T_y-y$ has no
		neighbours outside $T_y$.
		Put $G'=G-V(T_y)$ and
		$\widetilde G=G-(V(T_y)\setminus\{y\})$.
		Then $G=T_y\cup\widetilde G$ and
		$V(T_y)\cap V(\widetilde G)=\{y\}$.
		Since $\widetilde G-y=G'$, Lemma~\ref{lem:tree-reduction} gives
		$\nu_k(G)=\nu_k(G')+1$ and
		$\tau_k(G)=\tau_k(G')+1$.
		Since $G'$ is a proper induced subgraph of $G$,
		induction gives $\nu_k(G')=\tau_k(G')$, and hence
		$\nu_k(G)=\tau_k(G)$.
		We may therefore assume that every $G_x$ with
		$x\neq x^*$ is $P_k$-free.

		Put $D=\{u\in V(H)\setminus\{x^*\}:h_B(u)\geq s\}$.
		For every $u\in D$, choose a path $L_u$ of length
		$s$ starting at $u$ and otherwise outside $B$.
		For each $u\in D$, add to $H$ a distinct new vertex adjacent only to
		$u$, obtaining $H^+$.
		This graph is bipartite, connected, and contains a cycle.
		Identify the subdivision of each new edge with
		the corresponding path $L_u$, and put
		$B^+=\operatorname{Sub}_s(H^+)$.
		The block attachment property ensures that the
		paths $L_u$ are pairwise vertex-disjoint outside
		their initial vertices and avoid $G_{x^*}-x^*$.
		Thus $B^+$ is identified with a subgraph of $G$
		disjoint from $G_{x^*}-x^*$.
		Put $m=\nu(H^+)=\tau(H^+)$, where the equality
        follows from K\H{o}nig--Egerv\'ary theorem.
        Replacing each auxiliary leaf in a minimum vertex
        cover by its neighbour shows that $H^+$ has a
        minimum vertex cover contained in $V(H)$.
        Let $C$ be any such minimum vertex cover.
        Since every auxiliary leaf is adjacent only to
        its corresponding vertex in $D$, we have
        $D\subseteq C$. In particular, $|C|=m$. Let $G^\circ=G-(V(G_{x^*})\setminus\{x^*\})$.
        Then we have the following claim.

    \noindent\textbf{Claim.} $G^\circ-C$ is $P_k$-free. Moreover, if $x^*\notin C$, then the component of $G^\circ-C$ containing $x^*$ is an $x^*$-rooted tree of height at most $s-1$.

		 \noindent{\bf Proof of the Claim:} Since $C$ covers every edge of $H$, each component of $B-C$ contains at most one old vertex. Since every cycle of $B$ contains at least two old vertices, each component of $B-C$ is a tree. Adjoin to each such component all the outside parts attached at its vertices other than $x^*$. By our choice of $B$, these outside parts are trees, and distinct parts cannot reconnect outside $B$ by the block attachment property.
		Thus each resulting graph is a tree.

        Consider any tree obtained in this way.
        If it contains an old vertex $u\neq x^*$,
        then $u\notin C$ implies $u\notin D$, and hence
        $h_B(u)\leq s-1$.
        For an internal vertex $x_j^e$ of a subdivided
        edge incident with $u$, Type I gives
        $j+h_B(x_j^e)\leq s-1$ and
        $s-j+h_B(x_j^e)\leq s-1$.
        Thus this tree has height at most $s-1$ when
        rooted at $u$, and every path in it has length
        at most $2s-2<k-1$.

		If the tree contains the old vertex $x^*$,
        then $x^*\notin C$, and all neighbours of
        $x^*$ in $H$ belong to $C$.
        For each edge $e$ incident with $x^*$ and each
        internal vertex $z$ on its subdivision, let $d$
        be the distance from $x^*$ to $z$ along that
        subdivision.
        The Type I bounds give $d+h_B(z)\leq s-1$.
        Since the outside part at $x^*$ has been removed
        from $G^\circ$, this tree is rooted at $x^*$
        and has height at most $s-1$.
        Its paths therefore have length at most
        $2s-2<k-1$.

		If the tree contains no old vertex,
        its portion in $B$ lies inside a single subdivided edge.
        For $i<j$, a path joining vertices in the trees
        attached at $x_i^e$ and $x_j^e$ has length at most
        $h_B(x_i^e)+(j-i)+h_B(x_j^e)
        \leq(i-1)+(j-i)+(s-j-1)=s-2$.
        A path contained in the tree attached at $x_i^e$
        has length at most $2h_B(x_i^e)\leq s-2$.
        Thus every path in this tree has length at most
        $s-2$, and hence it contains no $P_k$.

		Finally, since all outside parts attached at vertices
        of $B-C$ have already been included above, each
        component of $G^\circ-C$ disjoint from $B$ is
        contained in $G_x-x$ for some old vertex
        $x\in C\setminus\{x^*\}$, and is $P_k$-free by
        our assumption on $G_x$. \qed

		  We distinguish two cases according to whether $x^*$ belongs to some minimum vertex cover of $H^+$.
		
		\medskip
        \noindent
        \textbf{Case 1. $x^*$ belongs to some minimum
        vertex cover of $H^+$.}

		Starting with such a cover and replacing its
		auxiliary leaves by their neighbours preserves
		$x^*$, so we may choose $C$ with $x^*\in C$.
		Put $R=G_{x^*}-x^*$.
		By induction, applied to its components,
		$\nu_k(R)=\tau_k(R)$.
		Let $M^+$ be a maximum matching of $H^+$.
        By Lemma~\ref{lem:lift}, applied to $M^+$,
        $B^+$ contains $m$ pairwise vertex-disjoint
        copies of $P_k$, all disjoint from $R$.
		Hence $\nu_k(G)\geq m+\nu_k(R)$.

		If $Z_R$ is a minimum $k$-vertex cover of $R$,
		then $C\cup Z_R$ is a $k$-vertex cover of $G$. Indeed, since $x^*\in C$, every $P_k$ avoiding
		$C$ either lies entirely in $R$ or is contained
		in $G^\circ-C$. In the former case it meets
		$Z_R$, while the latter is impossible by the
		preceding observation that $G^\circ-C$ is $P_k$-free.
		Therefore $\tau_k(G)\leq m+\tau_k(R)$.
		It follows that
		$m+\nu_k(R)\leq\nu_k(G)\leq\tau_k(G)
		\leq m+\tau_k(R)=m+\nu_k(R)$,
		and the desired equality holds.

        \medskip
        \noindent
        \textbf{Case 2. $x^*$ belongs to no minimum
		vertex cover of $H^+$.}

		Restricting a minimum vertex cover of $H^+$
        to $H^+-x^*$ gives $\tau(H^+-x^*)\leq m$.
        If $\tau(H^+-x^*)<m$, a minimum vertex cover of
        $H^+-x^*$ together with $x^*$ would give a vertex
        cover of $H^+$ of size at most $m$ containing
        $x^*$. This would be a minimum vertex cover of
        $H^+$, contrary to our assumption.
        Thus $\tau(H^+-x^*)=m$.
		By K\H{o}nig--Egerv\'ary theorem, $H^+-x^*$ has a matching
		$M$ of size $m$.
		Thus $M$ is a maximum matching of $H^+$ that
		does not saturate $x^*$.
		The strengthened conclusion of
		Lemma~\ref{lem:lift} gives $m$ pairwise
		vertex-disjoint copies of $P_k$ in $B^+$ that
		avoid $x^*$ and all internal subdivision vertices
		of some edge $e_0$ incident with $x^*$.
		Since no auxiliary edge is incident with $x^*$,
		we have $e_0\in E(H)$.
		Write its subdivision path as
		$x^*x_1^{e_0}\cdots x_{s-1}^{e_0}y$, and put
		$P_0=x^*x_1^{e_0}\cdots x_{s-1}^{e_0}$ and
		$Q=G[V(G_{x^*})\cup V(P_0)]$.
		The other old endpoint $y$ does not belong to
		$Q$, so $Q$ is a proper induced subgraph of $G$.
		It is connected, and induction gives
		$\nu_k(Q)=\tau_k(Q)$.
		The $m$ paths obtained from $M$ avoid $Q$,
		because $B^+$ meets $G_{x^*}$ only at $x^*$
		and they also avoid $V(P_0)$.
		Consequently, $\nu_k(G)\geq m+\nu_k(Q)$.
		
		We next construct a $k$-vertex cover of $G$.
        The path $P_0$ is a pendant path of $Q$ attached
        at $x^*$.
        Indeed, $y\notin V(Q)$, and the block attachment
        property prevents any vertex of $P_0-x^*$ from
        having a neighbour in $G_{x^*}-x^*$.
        Since $P_0-x^*$ has only $s-1$ vertices,
        every $P_k$ in $Q$ meeting $P_0-x^*$ must contain
        $x^*$.
        Thus, by replacing all vertices of
        $P_0-x^*$ in a minimum $k$-vertex cover by
        $x^*$, if necessary, we may choose a minimum
        $k$-vertex cover $Z$ of $Q$ such that
        $Z\cap V(P_0-x^*)=\varnothing$.
        Choose a minimum vertex cover $C$ of $H^+$
        contained in $V(H)$.
        Since $x^*$ belongs to no minimum vertex cover
        of $H^+$, we have $x^*\notin C$.
        Moreover, $V(Q)\cap V(H)=\{x^*\}$, so
        $C\cap Z=\varnothing$.
        We claim that $C\cup Z$ is a $k$-vertex cover
        of $G$.

        Suppose otherwise, and let $P$ be a $P_k$
        avoiding $C\cup Z$.
        It cannot lie entirely in $G^\circ$, because
        $G^\circ-C$ is $P_k$-free.
        Nor can it lie entirely in $G_{x^*}$, because
        $G_{x^*}\subseteq Q$ and $Z$ covers $Q$.
        By the block attachment property, $G_{x^*}$
        and $G^\circ$ meet only at $x^*$ and have no
        edges between their remaining vertex sets.
        Thus $P$ passes through $x^*$, with one end in
        $G_{x^*}-x^*$ and the other in $G^\circ-x^*$.
        Since $P$ avoids $C$, its portion in $G^\circ$
        lies in the component of $G^\circ-C$ containing
        $x^*$. By the preceding claim, this component
        is a tree rooted at $x^*$ of height at most
        $s-1$. Hence the portion of $P$ on the
        $G^\circ$ side has length at most $s-1$.
        Since $P$ has length $2s-1$, its portion in
        $G_{x^*}$ has length at least $s$.
        Let $R_P$ be the length-$s$ initial segment of
        this portion starting at $x^*$.
        The paths $R_P$ and $P_0$ meet only at $x^*$,
        so $R_P\cup P_0$ is a $P_k$ in $Q$.
        Moreover, it avoids $Z$: $R_P$ avoids $Z$
        because it is a subpath of $P$,
        $P_0-x^*$ avoids $Z$ by our choice of $Z$,
        and $x^*\notin Z$ because $P$ avoids $Z$.
        This contradicts the fact that $Z$ is a
        $k$-vertex cover of $Q$.
        Therefore, $C\cup Z$ is a $k$-vertex cover
        of $G$. Since $C\cap Z=\varnothing$,
        we obtain $\tau_k(G)\leq m+\tau_k(Q)$.
        Combining the two bounds gives
        $m+\nu_k(Q)\leq\nu_k(G)\leq\tau_k(G)
        \leq m+\tau_k(Q)=m+\nu_k(Q)$.
        Thus $\nu_k(G)=\tau_k(G)$, completing the
        induction.
	\end{proof}

	\begin{theorem}
		\label{thm:main}
		For every even integer $k=2s\geq 4$,
		$\mathcal{G}'_k=\mathcal{H}'_k$.
	\end{theorem}
	
	\begin{proof}
		Membership in either class is determined componentwise.
		To show that $\mathcal{G}'_k \subseteq \mathcal{H}'_k$, we show that
		$G\in\mathcal{H}'_k$ for every connected graph $G\in\mathcal{G}'_k$.
		If $G$ is a tree, it has no nontrivial blocks,
		and hence $G\in\mathcal{H}'_k$.
		If $G$ is a cycle, then
		Lemma~\ref{lem:cycle-conditions}(i) gives
		$|V(G)|=2sm$ for some positive integer $m$.
		Thus $G=\operatorname{Sub}_s(C_{2m})$, where
		$C_2$ denotes the multigraph consisting of two
		vertices joined by two parallel edges.
		All outside heights are zero, so the Type I
		condition holds and $G\in\mathcal{H}'_k$.
		We may therefore assume that $G$ is neither
		a tree nor a cycle. Let $B$ be an arbitrary nontrivial block of $G$.
		Since $B$ is an induced subgraph of $G$ and
		$\mathcal{G}'_k$ is hereditary, we have
		$B\in\mathcal{G}'_k$.
		We distinguish two cases according to whether $B$
		is a cycle.

		\medskip
		\noindent
		\textbf{Case 1. $B$ is not a cycle.}
		
		Since $B$ is 2-connected and is not a cycle,
		its edges decompose into maximal chains whose
		endvertices have degree at least $3$ and whose
		internal vertices have degree $2$ in $B$.
		No such chain can be closed, since its common
		endvertex would then be a cutvertex of $B$.
		Thus these chains are paths with distinct
		endvertices, and their edge sets partition $E(B)$.
		Let $P=u_0\cdots u_\ell$ be any such path.
		Since $B$ is 2-connected, an edge of $P$ belongs
		to a cycle $C$.
		As every internal vertex of $P$ has degree $2$
		in $B$, the cycle $C$ contains the entire path $P$.
		Moreover, every cycle of $B$ is chordless.
		Indeed, a chord would divide a cycle into two
		cycles whose lengths sum to the length of the
		original cycle plus $2$.
		By Lemma~\ref{lem:cycle-conditions}(i), all three
		cycle lengths are divisible by $2s$, which would
		imply $2s\mid2$, a contradiction.
		Consequently, each of $u_0$ and $u_\ell$ has
		a neighbour outside $V(C)$.
		
		Since $B$ is 2-connected, every component of
		$B-V(C)$ has at least two distinct neighbours
		on $C$.
		For each $u\in\{u_0,u_\ell\}$, choose a component
		of $B-V(C)$ containing a neighbour of $u$.
		This component has another neighbour
		$v_u\in V(C)\setminus\{u\}$.
		Thus there exists a path $R_u$ from $u$ to $v_u$
		whose internal vertices lie outside $V(C)$.
		Let $t_u$ denote its length, and let $a_u$ be
		the length of one of the two $u$--$v_u$ arcs
		of $C$.
		The two cycles formed by $R_u$ and these arcs
		have lengths $t_u+a_u$ and
		$t_u+|V(C)|-a_u$.
		By Lemma~\ref{lem:cycle-conditions}(i), $2s$ divides
		both lengths and $|V(C)|$. Since the sum of the two
		lengths is $2t_u+|V(C)|$, it follows that $2s\mid 2t_u$,
		and hence $s\mid t_u$.
		In particular, $t_u\geq s$.
		For each $u\in\{u_0,u_\ell\}$, the initial
		segment of length $s-1$ of $R_u$ therefore has
		all its other vertices outside $V(C)$.
		Index $C=v_0\cdots v_{n-1}v_0$, where
		$n=|V(C)|$, in the direction of $P$, and write
		$u_0=v_a$ and $u_\ell=v_b$.
		Since the two segments have total length
		$2s-2<k$, Lemma~\ref{lem:phase}(2) gives
		$A_{s-1}(a)\cap A_{s-1}(b)\neq\varnothing$.
		As $A_{s-1}(i)=\{i,i+s\}$, with phases taken
		modulo $2s$, we obtain $a\equiv b\pmod{s}$.
	Note that $2s\mid n$, which implies $s\mid n$. Combining this with $b-a\equiv\ell\pmod n$, we obtain $s\mid\ell$.
		
		By the preceding argument, the length of every
		such maximal path is divisible by $s$.
		Construct a multigraph $H$ by replacing every
		maximal path $u_0u_1\cdots u_{sp}$ of the above
		form, where $p\geq1$, by the path
		$u_0u_s\cdots u_{sp}$ of length $p$.
		Then $B=\operatorname{Sub}_s(H)$.
		The distinctness of the endvertices of these
		paths ensures that $H$ is loopless.
		Moreover, $H$ is connected, contains a cycle,
		and is not itself a cycle.
		Every cycle of length $p$ in $H$ corresponds
		to a cycle of length $sp$ in $B$. Recall that $k=2s$ and $G\in \mathcal{G}'_k$.
		By Lemma~\ref{lem:cycle-conditions}(i),
		$2s\mid sp$, so $p$ is even.
		Therefore, $H$ is bipartite.
		Fix a bipartition $(U,W)$ of $H$.
		For each edge $e=uw\in E(H)$, with $u\in U$
		and $w\in W$, write its subdivision path as
		$ux_1^e\cdots x_{s-1}^e w$.
		We establish the following two claims.
		
		\begin{claim}
			\label{claim:height-bound}
			For every $e\in E(H)$ and
			$j\in\{1,\ldots,s-1\}$, we have
			$h_B(x_j^e)\leq\max\{j-1,s-j-1\}$.
		\end{claim}
		
		\noindent{\bf Proof of  Claim 1: }
			Fix $e=uw\in E(H)$, where $u\in U$ and
			$w\in W$, and $j\in\{1,\ldots,s-1\}$.
			Let $Q$ be a cycle of $H$ containing $e$.
			Let $C$ be the subdivision of $Q$ in $B$.
			Since $H$ is connected and is not a cycle,
			there exist a vertex $z\in V(Q)$ and an edge
			$f\in E(H)\setminus E(Q)$ incident with $z$.
			Let $T$ be the initial segment of length $s-1$
			of the subdivided path corresponding to $f$,
			starting at $z$.
			All vertices of $T$ other than $z$ lie outside
			$V(C)$.
			Orient and index $C$ so that $u=v_0$ and
			$x_j^e=v_j$, and write $z=v_t$.
			Since $H$ is bipartite, the old vertices in
			$U$ and $W$ on $C$ have indices congruent to
			$0$ and $s$ modulo $2s$, respectively.
			Hence $t\equiv0$ or $s\pmod{2s}$ and $A_{s-1}(t)=\{0,s\}$.
			
			Let $h=h_B(x_j^e)$.
			If $h\geq s$, choose a path $L$ of length $s$
			starting at $x_j^e$ and otherwise outside $B$.
			The paths $L$ and $T$ have total length
			$2s-1<k$, and all their vertices other than
			their initial vertices lie outside $V(C)$.
			Applying Lemma~\ref{lem:phase}(2) in $G$ gives
			$\{0,s\}\cap A_s(j)\neq\varnothing$.
			This is impossible because $A_s(j)=\{j\}$
			for $1\leq j\leq s-1$.
			Thus $h\leq s-1$.
			If $h=0$, the desired inequality is immediate.
			Otherwise, choose a path of length $h$ starting
			at $x_j^e$ and otherwise outside $B$.
			Its length together with that of $T$ is
			$h+s-1\leq2s-2<k$.
			Another application of Lemma~\ref{lem:phase}(2)
			in $G$ yields
			$\{0,s\}\cap A_h(j)\neq\varnothing$.
			By the definition of $A_h(j)$,
			$0\in A_h(j)$ if and only if $h\leq j-1$,
			whereas $s\in A_h(j)$ if and only if
			$h\leq s-j-1$.
			At least one of these inequalities therefore
			holds, giving
			$h_B(x_j^e)\leq\max\{j-1,s-j-1\}$. \qed

		\begin{claim}
			\label{claim:orientation}
			Let $(U,W)$ be a bipartition of $H$, with each
			subdivided edge indexed from its endpoint in $U$.
			There do not exist edges $e,f\in E(H)$,
			not necessarily distinct, and indices
			$i,j\in\{1,\ldots,s-1\}$ such that
			$h_B(x_i^e)\geq i$ and
			$h_B(x_j^f)\geq s-j$.
		\end{claim}
		
		\noindent{\bf Proof of Claim 2:} Suppose that such edges and indices exist.
			Claim~\ref{claim:height-bound} gives $i\le h_B(x_i^e)\le s-i-1$ and $s-j\le h_B(x_j^f)\le j-1$. Thus,
			$2i\leq s-1$ and $2(s-j)\leq s-1$.
			By the 2-connectivity of $B$, the subdivision
			paths of $e$ and $f$ lie on a common cycle $C$
			of $B$.
			Let $Q$ be the corresponding cycle of $H$.
			Since $H$ is connected and is not a cycle,
			some $z\in V(Q)$ is incident with an edge
			$g\notin E(Q)$.
			The initial segment of length $s-1$ of the
			subdivision of $g$, starting at $z$, is a path
			$L_0$ whose other vertices lie outside $C$.
			Choose paths $L_1$ and $L_2$ of lengths $i$
			and $s-j$, starting at $x_i^e$ and $x_j^f$,
			respectively, and otherwise outside $B$.
			Write $e=uw$ with $u\in U$.
			Index $C$ so that $u=v_0$ and $x_i^e=v_i$,
			and write $z=v_t$ and $x_j^f=v_b$.
			Then $A_{s-1}(t)=\{0,s\}$ and bipartiteness gives
			$b\equiv j\pmod{2s}$ or $b\equiv -j\pmod{2s}$.
			The three paths have total length
			$(s-1)+i+(s-j)\leq2s-2<k$.
			Thus Lemma~\ref{lem:phase}(2), applied in $G$,
			yields
			$A_{s-1}(t)\cap A_i(i)\cap
			A_{s-j}(b)\neq\varnothing$.
			However, the phase-set formula gives
			$0\notin A_i(i)$ and
			$s\notin A_{s-j}(b)$, since
			$b\equiv j\pmod{2s}$ or $b\equiv -j\pmod{2s}$.
			As $A_{s-1}(t)=\{0,s\}$, the intersection
			is empty, a contradiction. \qed
	
		If every internal subdivision vertex satisfies
		$h_B(x_j^e)\leq\min\{j-1,s-j-1\}$, then $B$
		is of Type I.
		We may therefore assume that some internal subdivision
		vertex violates (I). After possibly interchanging $U$ and
		$W$ and reindexing the subdivision paths, choose
		$e_0=u_0w_0\in E(H)$ and
		$t_0\in\{1,\ldots,s-1\}$ such that
		$h_B(x_{t_0}^{e_0})\geq t_0$.
		Claim~\ref{claim:orientation} then gives
		$h_B(x_j^e)\leq s-j-1$ for every $e\in E(H)$
		and $j\in\{1,\ldots,s-1\}$.
		Thus (II2) holds.

		We shall repeatedly use the following consequence
		of Lemma~\ref{lem:phase}(2).
		Let $C$ be a cycle of $B$ containing a vertex
		$a\in U$ and the subdivided path of an edge
		$e\in E(H)$ for which $h_B(x_j^e)\geq j$ for some
		$j\in\{1,\ldots,s-1\}$.
		Then there is no path of length $s$ starting
		at $a$ whose other vertices lie outside $V(C)$.
		Indeed, together with a path of length $j$
		starting at $x_j^e$ and otherwise outside $B$,
		such a path would give two paths of total length
		$s+j\leq2s-1$.
		Index $C$ so that $a=v_0$. The length-$s$ path forces
		phase $0$, whereas the path of length $j$ excludes it,
		since the index of $x_j^e$ is congruent to $j$ or $-j$
		modulo $2s$ and $0\notin A_j(j)\cup A_j(-j)$.
		This contradicts Lemma~\ref{lem:phase}(2).
		
		Suppose that $h_B(a)\geq s$ for some $a\in U$.
		By the 2-connectivity of $B$, there is a cycle
		$C$ containing $a$ and the subdivision of $e_0$.
		A path of length $s$ starting at $a$ and otherwise
		outside $B$ contradicts the preceding observation.
		Hence $h_B(a)\leq s-1$ for every $a\in U$,
		and (II1) follows.
		
		Since $B$ is 2-connected, $H$ has no cutvertex.
		Thus, when $|V(H)|\geq3$, $H$ is 2-connected
		and every vertex has at least two distinct
		neighbours.
		Assume that $|V(H)|\geq3$, and fix $a\in U$.
		If $|N_H(a)|\geq3$, choose a shortest cycle $Q$
		of $H$ containing $a$ and $e_0$.
		Choose a neighbour $y$ of $a$ that is not one
		of its neighbours along $Q$.
		Then $y\notin V(Q)$; otherwise, $ay$ would be
		a chord, and the chord together with the
		$a$--$y$ arc containing $e_0$ would form a shorter
		cycle containing $a$ and $e_0$.
		Let $C$ be the subdivision of $Q$ in $B$.
		The subdivision of an edge joining $a$ and $y$
		is a path of length $s$ starting at $a$ and
		otherwise outside $V(C)$, contradicting the
		preceding observation.
		Therefore $|N_H(a)|\leq2$, and hence
		$|N_H(a)|=2$.
		This proves (II3).

		Still assuming $|V(H)|\geq3$, suppose that
		$h_B(x_j^e)\geq j$ for some $e=uw\in E(H)$
		and $j\in\{1,\ldots,s-1\}$, where $u\in U$
		and $w\in W$.
		If another edge $e'\neq e$ joins $u$ and $w$,
		let $Q$ be the 2-cycle formed by $e$ and $e'$,
		and let $C$ be its subdivision in $B$.
		Since $u$ has at least two distinct neighbours,
		choose $y\in N_H(u)\setminus\{w\}$.
		The subdivision of an edge joining $u$ and $y$
		is a path of length $s$ starting at $u$ and
		otherwise outside $V(C)$, again contradicting
		the preceding observation.
		Thus $e$ is the unique edge joining $u$ and $w$,
		which proves (II4).
		Consequently, if $B$ is not of Type I, then
		it satisfies (II1)--(II4) and is of Type II.
		This completes Case 1.

		\medskip
		\noindent
		\textbf{Case 2. $B$ is a cycle.}
		
		By Lemma~\ref{lem:cycle-conditions}(i), we have
		$B=C_{2sm}=v_0v_1\cdots v_{2sm-1}v_0$
		for some positive integer $m$.
		Put $h_i=h_B(v_i)$, with vertex indices taken
		modulo $2sm$.
		For integers $a,b$, let $d(a,b)$ denote the
        cyclic distance between their residue classes
        modulo $2s$.

\noindent{\bf Claim 3.}
(1) If $h_i\le s-1$ for all $i$, then there exists $c\in\mathbb Z_{2s}$ such that $h_i\le d(i,c)-1$ for all $i\not\equiv c\pmod{2s}$.

(2) Let $c$ be an integer with $h_c\ge s$. If no $b\equiv c+s\pmod{2s}$ satisfies $h_b\ge s$, then $h_i\le d(i,c)-1$ for all $i\not\equiv c\pmod{2s}$. If such a $b$ exists, then $h_i\le\min\{d(i,c),d(i,c+s)\}-1$ for all $i$ with $i\not\equiv c$ and $i\not\equiv c+s\pmod{2s}$.

\smallskip
\noindent{\bf Proof of Claim 3:} Note that all assertions are trivial when $h_i=0$, since $d(i,c)\ge1$ and $d(i,c+s)\ge1$ whenever $i\not\equiv c$ and $i\not\equiv c+s\pmod{2s}$; we therefore use a path of positive length only in the case $h_i>0$.

(1) Recall that $h_i\le s-1$ for every $i$. Let $T_i$ be the component of $G-(V(B)\setminus\{v_i\})$ containing $v_i$. If $T_i$ contained a cycle, a shortest path from $v_i$ to that cycle, followed by $2s-1$ consecutive edges of the cycle, would give a path of length at least $2s-1$ and hence $h_i\ge 2s-1$, a contradiction. Thus every $T_i$ is a tree. For each $i$, choose a longest path $R_i$ in $T_i$ starting at $v_i$, and let $F$ be the subgraph induced by $V(B)\cup\bigcup_i V(R_i)$. By the block attachment property, $F$ is obtained from the cycle $B\cong C_{2sm}$ by attaching at each $v_i$ a pendant path of length $h_i$. Since $F\in\mathcal{G}'_k$, Lemma~\ref{lem:shortcircle} gives $\nu_k(F)=\tau_k(F)=m$. Let $X$ be a minimum $k$-vertex cover of $F$. The $m$ pairwise vertex-disjoint $k$-paths in $B$ force $X\subseteq V(B)$, so $X$ is also a minimum $k$-vertex cover of $B$. By Lemma~\ref{lem:cycle-conditions}(ii), $X=X_c=\{v_i:i\equiv c\pmod{2s}\}$ for some $c\in\{0,\ldots,2s-1\}$. Since $X_c$ covers $F$, the phase-set formula gives $c\in A_{h_i}(i)$ whenever $h_i>0$, and hence $h_i\le d(i,c)-1$ for all such $i$ with $i\not\equiv c\pmod{2s}$. Together with the trivial case $h_i=0$, this proves (1), with the $c$ produced above.

(2) Recall that $h_c\ge s$. Choose a path of length $s$ starting at $v_c$ and otherwise outside $B$. Suppose first that $i\not\equiv c$ and $i\not\equiv c+s\pmod{2s}$ and $h_i\ge s-1$. Choose a path of length $s-1$ starting at $v_i$ and otherwise outside $B$. The two paths have total length $2s-1<k$, so Lemma~\ref{lem:phase}(2) gives $A_s(c)\cap A_{s-1}(i)\neq\varnothing$. Since $A_s(c)=\{c\}$ and $A_{s-1}(i)=\{i,i+s\}$, this is impossible. Hence $h_i\le s-2$ whenever $i\not\equiv c$ and $i\not\equiv c+s\pmod{2s}$.

If no $b\equiv c+s\pmod{2s}$ satisfies $h_b\ge s$, then $h_i\le s-1$ for $i\equiv c+s\pmod{2s}$, since $h_i\ge s$ would make $b=i$ such an index. For each $i$ with $i\not\equiv c$, $i\not\equiv c+s\pmod{2s}$ and $h_i>0$, choose a path of length $h_i$ starting at $v_i$ and otherwise outside $B$. This path and the path of length $s$ starting at $v_c$ have total length $s+h_i\le 2s-2$, so Lemma~\ref{lem:phase}(2) gives $c\in A_{h_i}(i)$ and hence $h_i\le d(i,c)-1$. For $i\equiv c+s\pmod{2s}$ the same bound follows from $h_i\le s-1$ and $d(i,c)=s$. Thus $h_i\le d(i,c)-1$ for all $i\not\equiv c\pmod{2s}$.

Otherwise, fix $b\equiv c+s\pmod{2s}$ with $h_b\ge s$ and take a path of length $s$ starting at $v_b$ and otherwise outside $B$. For every $i$ with $i\not\equiv c$, $i\not\equiv c+s\pmod{2s}$ and $h_i>0$, choose a path of length $h_i$ starting at $v_i$ and otherwise outside $B$. Since $h_i\le s-2$, Lemma~\ref{lem:phase}(2) applies separately to this path and each of the two paths of length $s$ starting at $v_c$ and $v_b$, giving $c\in A_{h_i}(i)$ and $b\in A_{h_i}(i)$; as $b\equiv c+s\pmod{2s}$, the latter says $c+s\in A_{h_i}(i)$. Consequently, $h_i\le\min\{d(i,c),d(i,c+s)\}-1$ for all $i$ with $i\not\equiv c$ and $i\not\equiv c+s\pmod{2s}$. \qed
		
		With $c$ chosen in the relevant case above,
		construct $H$ by taking
		$\{v_{c+ts}:t\in\mathbb Z_{2m}\}$
		as its vertex set and replacing each segment
		of $B$ of length $s$ between consecutive such
		vertices by an edge.
		Then $B=\operatorname{Sub}_s(H)$, where
		$H=C_{2m}$ if $m\geq2$, while for $m=1$,
		$H$ consists of two vertices joined by two
		parallel edges.
		Take the bipartition $(U,W)$ with
		$U=\{v_i:i\equiv c+s\pmod{2s}\}$ and
		$W=\{v_i:i\equiv c\pmod{2s}\}$.
		For each internal subdivision vertex $x_j^e$,
		write $x_j^e=v_i$, with the corresponding path
		oriented from $U$ to $W$.
		Then $i\equiv c+s+j\pmod{2s}$ or $i\equiv c+s-j\pmod{2s}$ , so
		$d(i,c+s)=j$ and $d(i,c)=s-j$.
		
		If each of the residue classes $c$ and $c+s$ contains the index of a vertex of height at least $s$, then
		$h_B(x_j^e)\leq\min\{j-1,s-j-1\}$ by Claim $3$.
		Thus $B$ is of Type I.
		In the other two cases, we have
		$h_i\leq d(i,c)-1$ whenever
		$i\not\equiv c\pmod{2s}$, and
		$h_i\leq s-1$ whenever
		$i\equiv c+s\pmod{2s}$.
		Therefore $h_B(u)\leq s-1$ for every $u\in U$,
		and
		$h_B(x_j^e)\leq d(i,c)-1=s-j-1$.
		Thus (II1) and (II2) hold.
		If $m\geq2$, then $H$ is a simple cycle,
		so (II3) and (II4) hold automatically.
		For $m=1$, these two conditions are not required.
		Hence $B$ is of Type II in these two cases.
		
		Altogether, every nontrivial block of $G$ is of
		Type I or Type II.
		It follows that $G\in\mathcal{H}'_k$, which implies
		$\mathcal{G}'_k\subseteq\mathcal{H}'_k$.
		
		To prove that $\mathcal{H}'_k\subseteq\mathcal{G}'_k$,
        by Lemma~\ref{lem:heredity}, it suffices to show that
        $\nu_k(G)=\tau_k(G)$ for every $G\in\mathcal{H}'_k$.
        We proceed by induction on $|V(G)|$.
        By additivity, we may assume that $G$ is connected.
        If $G$ contains a nontrivial block $B$ of Type~II,
        then Lemma~\ref{lem:typeII}, with $R=G-V(B)$,
        gives $\nu_k(G)=|W|+\nu_k(R)$ and
        $\tau_k(G)=|W|+\tau_k(R)$, where $(U,W)$ is
        the bipartition in the Type~II representation of $B$.
        By Lemma~\ref{lem:heredity} and induction,
        $\nu_k(R)=\tau_k(R)$, and hence $\nu_k(G)=\tau_k(G)$.
        Otherwise, every nontrivial block of $G$ is of
        Type~I, and Lemma~\ref{lem:typeI} directly gives
        $\nu_k(G)=\tau_k(G)$.
        Thus $\mathcal{H}'_k\subseteq\mathcal{G}'_k$,
        completing the proof.
	\end{proof}
	
\noindent{\bf Use of AI Tools:} This paper builds upon the results of Bessy et al.\cite{Bessy2019} for $k=3,4$ and odd $k$. The authors manually derived the proof for the case $k=6$, which served as the foundation for the generalization presented here. A generative AI tool was utilized to assist in drafting the initial manuscript based on the authors' derivations. The authors subsequently performed a comprehensive review and revision of the proofs to ensure their correctness and rigor.

	
	
	
	\bibliographystyle{abbrv}
	\bibliography{references}
	
	\end{document}

%% file: phase-arc.tex
\begin{tikzpicture}[x=1cm,y=1cm,font=\small,
  cover/.style={circle,fill=black,inner sep=0pt,minimum size=4.8pt},
  vertex/.style={circle,draw=black,fill=white,line width=.65pt,
                 inner sep=0pt,minimum size=4.4pt}]
  \coordinate (L) at (0,0);
  \coordinate (A) at (.58,0);
  \coordinate (I) at (3.95,0);
  \coordinate (D) at (6.70,0);
  \coordinate (R) at (7.28,0);
  \coordinate (T) at (3.95,1.38);

  \draw[line width=.8pt] (L) -- (1.55,0) (1.99,0) -- (4.99,0)
                        (5.43,0) -- (R) (I) -- (3.95,.54)
                        (3.95,.89) -- (T);
  \draw[line width=.8pt,densely dotted] (1.55,0) -- (1.99,0)
                        (4.99,0) -- (5.43,0)
                        (3.95,.54) -- (3.95,.89);
  \node[cover,label=above:$v_{i+t-2s}$] at (L) {};
  \node[vertex] at (A) {};
  \node[vertex,label=above left:$v_i$] at (I) {};
  \node[vertex] at (D) {};
  \node[cover,label=above:$v_{i+t}$] at (R) {};
  \node[vertex] at (T) {};
  \path (I) -- (T) node[pos=.62,left=4pt] {$Q$}
                    node[pos=.62,right=4pt] {$\ell$ vertices outside $C$};

  \draw[thin] ([yshift=-6pt]A) -- ([yshift=-10pt]A) --
     node[midway,below=1pt] {$2s-t$ vertices}
     ([yshift=-10pt]I) -- ([yshift=-6pt]I);
  \draw[thin] ([yshift=-10pt]I) --
     node[midway,below=1pt] {$t$ vertices}
     ([yshift=-10pt]D) -- ([yshift=-6pt]D);
\end{tikzpicture}